\documentclass[10pt,journal]{IEEEtran}
\usepackage[T1]{fontenc}
\usepackage{microtype}
\usepackage{flushend}
\usepackage{amsmath,amssymb,amsthm,bm}
\usepackage{graphicx}
\usepackage{booktabs}
\usepackage{algorithm}
\usepackage{algpseudocode}
\algrenewcommand\algorithmicindent{1.1em}
\usepackage{cite}
\usepackage{tikz}
\usepackage{url}
\usetikzlibrary{arrows.meta,positioning,calc}
\newtheorem{assumption}{Assumption}
\newtheorem{lemma}{Lemma}
\newtheorem{theorem}{Theorem}
\newtheorem{corollary}{Corollary}
\newtheorem{remark}{Remark}
\newcommand{\SO}{\mathrm{SO}(3)}

\makeatletter
\def\ps@draftheads{\def\@oddhead{\hfil\thepage}\def\@evenhead{\hfil\thepage}\def\@oddfoot{}\def\@evenfoot{}}
\makeatother
\begin{document}
\title{\huge Communication-Budgeted Semi-Decentralized\\ Rotation Averaging on $\SO$ With Certified Convergence}
\author{Cunhao Li$^1$, Jingmou Nie$^1$, Jizhou Ou$^{1,2}$, Zhengchao Zeng$^1$, Wei Xiao$^1$, Liming Deng$^1$, Zhan Li$^2$%
\thanks{$^1$ Hunan Vanguard Group Co., Ltd., Changsha 410100, China (e-mail: \{licunhao, niejingmou, oujizhou, zengzhengchao, xiaowei, dengliming\}@861china.com).}%
\thanks{$^2$ School of Astronautics, Harbin Institute of Technology, Harbin 150001, China (e-mail: zhanli@hit.edu.cn).}}
\maketitle
\thispagestyle{draftheads}
\begin{abstract}
This paper addresses the rotation averaging problem on $\mathrm{SO}(3)$ subject to a per-slot communication budget.
We develop a communication-budgeted rotation averaging (CBRA) algorithm within a semi-decentralized projected gradient framework, where cached local
update vectors are selectively refreshed through geometry-dependent communication scheduling.
By exploiting the intrinsic geometry of $\mathrm{SO}(3)$, we derive explicit Lipschitz bounds on the local update maps in exponential coordinates.
Under a verifiable average contraction condition, we establish the existence and uniqueness of the constrained minimizer and derive a computable error certificate that bounds the geodesic distance to the optimal rotation.
We further establish a budget-dependent R-linear convergence rate and explicit communication complexity bounds without requiring individual local update maps to be contractive.
Numerical experiments illustrate the theoretical results and demonstrate the communication efficiency of CBRA in achieving certified accuracy with heterogeneous local measurement distributions.
\end{abstract}

\begin{IEEEkeywords}
    Rotation averaging, communication constraints,
    semi-decentralized optimization, geometric analysis,
    certified convergence.
\end{IEEEkeywords}

\section{Introduction}
Estimating rotations from multiple noisy measurements is a fundamental problem in attitude determination,
robotic perception, cooperative sensing, and multi-robot simultaneous localization and mapping (SLAM)
\cite{markley,hartley,matsuka,liSLAM}.
In multi-sensor systems, individual sensing agents may acquire rotation measurements of a common target under different observation conditions~\cite{popescu}.
Intrinsic rotation averaging provides a natural approach to fusing these measurements by minimizing the aggregate squared geodesic distance on $\mathrm{SO}(3)$.
When measurements are distributed among sensing agents, centralizing the raw data may incur substantial
communication overhead~\cite{wangnavigation}.
Moreover, limited communication resources may restrict the number of agents that can exchange information with a coordinating node within each communication slot \cite{moscheduling}.
Under such constraints, a conventional full-gradient update requires multiple communication slots, potentially reducing the frequency of estimate updates.
These considerations motivate the development of rotation averaging algorithms that achieve a prescribed
optimization accuracy while satisfying a strict per-slot communication budget.

The geometric foundations of rotation averaging and optimization on Riemannian manifolds have been extensively investigated.
Hartley et al.~\cite{hartley} provided a systematic treatment of rotation averaging, including different
distance metrics, convexity properties, and convergence results.
The existence and uniqueness of Riemannian centers of mass were investigated in~\cite{afsari}, while the
convergence of Riemannian gradient descent was analyzed under explicit geometric conditions in~\cite{afsariGD}.
For networked systems, Tron et al.~\cite{tron} developed intrinsic consensus algorithms on Riemannian manifolds with bounded curvature.
Distributed pose-graph optimization with global optimality certification was investigated in
\cite{tianpgo}.
More recently, Li and Yi~\cite{liyi} studied semi-decentralized convex optimization on $\mathrm{SO}(3)$.
Although these studies provide important geometric and algorithmic foundations, their results do not directly address the design of selective communication mechanisms for intrinsic rotation averaging under a prescribed per-slot communication budget.

Communication-efficient optimization has received
considerable attention in distributed computing.
Incremental aggregated gradient (IAG) methods
\cite{iag} exploit historical gradients to reduce
the computational cost of individual iterations.
The double incremental aggregated gradient (DIAG)
method~\cite{diag} further aggregates historical iterates
and gradients using a fixed cyclic update rule.
In contrast, the lazily aggregated gradient (LAG)
method~\cite{lag} adaptively skips communication
by controlling the discrepancy between current and
historical gradients.
Historical local updates have also been exploited
to mitigate the effects of partial client participation
in federated learning~\cite{fedvarp}.
Related developments in manifold optimization include
communication-efficient parallel algorithms~\cite{sapar}
and distributed Riemannian optimization with lazy
communication~\cite{tianlazy}.
Tian and How~\cite{tian} employed spectral sparsification
to reduce communication costs in collaborative rotation
and translation estimation.
Despite these advances, the joint design of
geometry-dependent communication scheduling and
computable error certification for constrained
intrinsic rotation averaging under a hard per-slot
communication budget is not directly addressed by
the aforementioned approaches.
In particular, determining which agents should
communicate at each slot and quantifying the effect
of historical information on optimization accuracy
are two closely related challenges.

Motivated by the above considerations, this paper
develops a communication-budgeted rotation averaging
(CBRA) algorithm within a semi-decentralized projected
gradient framework.
The constrained rotation averaging problem is first
reformulated in exponential coordinates, allowing
local computations to be performed independently
by the sensing agents.
To reduce communication requirements, the coordinating
node maintains the most recently received local update
vectors and selectively refreshes them rather than
collecting fresh information from all agents at each
iteration.
While the aggregation mechanism builds on DIAG~\cite{diag},
CBRA employs explicit geometric bounds on the local update
maps to select agents under the prescribed communication
budget rather than relying on cyclic refreshes, and
incorporates a projection onto the feasible set.
This enables the coordinating node to update the common
rotation estimate at each communication slot while
satisfying the prescribed budget.
Furthermore, a computable error certificate is constructed
to characterize the accuracy of the current estimate
and provide a stopping criterion.
The resulting framework facilitates a systematic
analysis of convergence and communication complexity.

The proposed framework thus provides a unified approach
to communication scheduling and optimization accuracy
certification.
The main contributions of this paper are threefold.

\begin{enumerate}
    \item A semi-decentralized CBRA algorithm with
    geometry-dependent communication scheduling is
    proposed for rotation averaging subject to a per-slot communication budget.

    \item Explicit geometry-dependent Hessian and Lipschitz
    bounds are derived, yielding error certification,
    budget-dependent R-linear convergence, and communication
    complexity guarantees under an average contraction
    condition.

    \item Numerical experiments, including scheduling
    ablations, illustrate the theoretical results and
    evaluate the communication efficiency of CBRA under
    different communication budgets and measurement geometries.
\end{enumerate}

\section{Mathematical Background}
The special orthogonal group $\mathrm{SO}(3)$, representing three-dimensional rotations, is defined as
\begin{equation}
    \mathrm{SO}(3)=\left\{
    R\in\mathbb{R}^{3\times3}:
    R^\top R=I_3,\ \det(R)=1
    \right\},
\end{equation}
where $I_3$ denotes the $3\times3$ identity matrix, and $(\cdot)^\top$ and $\det(\cdot)$ denote the
transpose and determinant, respectively~\cite{chaturvedi2011rigid}.
Its associated Lie algebra is
$\mathfrak{so}(3)=
\{A\in\mathbb{R}^{3\times3}:A^\top=-A\}$.
For $u,v\in\mathbb{R}^3$, the hat operator
$(\cdot)^\wedge:\mathbb{R}^3\to\mathfrak{so}(3)$
satisfies $\widehat{u}v=u\times v$, where $\times$ denotes the vector cross product, while $(\cdot)^\vee$ denotes its inverse.
The tangent space at $R\in \mathrm{SO}(3)$ is given by $T_RSO(3)=\{R\widehat{u}:u\in\mathbb{R}^3\}$.
The standard bi-invariant Riemannian metric on $\mathrm{SO}(3)$ is defined as
\begin{equation}
    \begin{aligned}
        \langle R\widehat{u},R\widehat{v}\rangle_R
        &=\frac12\operatorname{tr}
        (\widehat{u}^{\top}\widehat{v})=u^\top v,
    \end{aligned}
    \label{eq:riemannian_metric}
\end{equation}
where $\operatorname{tr}(\cdot)$ denotes the matrix trace~\cite{hartley}.
The induced Riemannian norm satisfies $\|R\widehat{u}\|_R=\|u\|$, where $\|\cdot\|$ denotes the Euclidean vector norm and $\|\cdot\|_R$ denotes the Riemannian norm at $R$.

Under this metric, the Riemannian exponential map $\operatorname{Exp}_R:T_RSO(3)\to \mathrm{SO}(3)$ and its
local inverse, the Riemannian logarithm map $\operatorname{Log}_R$, are expressed as~\cite{boumal}
\begin{equation}
    \begin{aligned}
        \operatorname{Exp}_R(V)
        &=R\exp(R^\top V),\\
        \operatorname{Log}_R(Q)
        &=R\log(R^\top Q),
    \end{aligned}
    \label{eq:exp_log_maps}
\end{equation}
where $V\in T_RSO(3)$, $Q\in \mathrm{SO}(3)$, and $\exp(\cdot)$ and $\log(\cdot)$ denote the matrix exponential and principal matrix logarithm, respectively.
The logarithm map is uniquely defined for rotations with relative rotation angles smaller than $\pi$.
For such rotations, the geodesic distance is given by~\cite{hartley}
\begin{equation}
    d(R,Q)=\|\operatorname{Log}_R(Q)\|_R.
    \label{eq:geodesic_distance}
\end{equation}

The differential of the exponential map is characterized by the right Jacobian $J_r(x)\in\mathbb{R}^{3\times3}$.
For $x\in\mathbb{R}^3$, let $\theta=\|x\|$.
The right Jacobian is given by
\begin{equation}
    \begin{aligned}
        J_r(x)&=I_3-\frac{1-\cos\theta}{\theta^2}\widehat{x}
        +\frac{\theta-\sin\theta}{\theta^3}\widehat{x}^{\,2}\\
        &=\int_0^1\exp(-t\widehat{x})\,dt,
    \end{aligned}
    \label{eq:right_jacobian}
\end{equation}
for $\theta>0$, with $J_r(0)=I_3$ defined by continuity~\cite{gallier2020differential}.
For any $v\in\mathbb{R}^3$, it satisfies
\begin{equation}
    \left.
    \frac{d}{dt}
    \exp\bigl(\widehat{x+tv}\bigr)
    \right|_{t=0}
    =
    \exp(\widehat{x})\,
    \widehat{J_r(x)v},
    \label{eq:exp_differential}
\end{equation}
which relates variations in exponential coordinates to tangent vectors on $\mathrm{SO}(3)$.

Let $\mathcal D\subset\mathbb{R}^3$ be a nonempty
closed convex set, and let $\Pi_{\mathcal D}$
denote the Euclidean projection onto $\mathcal D$.
It is well known that $\Pi_{\mathcal D}$ is
nonexpansive~\cite{bertsekas}, i.e.,
\begin{equation}
    \|\Pi_{\mathcal D}(u)-\Pi_{\mathcal D}(v)\|
    \leq\|u-v\|,
    \quad \forall u,v\in\mathbb{R}^3.
    \label{eq:nonexp}
\end{equation}
Furthermore, let $f$ be differentiable on an
open neighborhood of $\mathcal D$ and convex
on $\mathcal D$. A point $x^\star\in\mathcal D$
minimizes $f$ over $\mathcal D$ if and only if
\begin{equation}
    x^\star=
    \Pi_{\mathcal D}
    \left(x^\star-\alpha\nabla f(x^\star)\right),
    \label{eq:fixed}
\end{equation}
for any $\alpha>0$~\cite{bertsekas}.
This fixed-point characterization holds for both
interior and boundary minimizers.

\section{Problem Formulation and Algorithm Design}
\subsection{Problem Formulation}
\begin{figure}[!t]
    \centering
    \begin{tikzpicture}[
        x=1cm,y=1cm,
        >=Latex,
        every node/.style={font=\footnotesize},
        agent/.style={
            draw,
            rounded corners=2pt,
            minimum width=1.25cm,
            minimum height=0.85cm,
            align=center,
            fill=black!3
        }
        ]

        \node[agent] (a1) at (-3.15,0)
        {Agent 1\\$\mathcal{S}_1$};

        \node[agent] (ai) at (-1.05,0)
        {Agent $i$\\$\mathcal{S}_i$};

        \node[agent] (aj) at (1.05,0)
        {Agent $j$\\$\mathcal{S}_j$};

        \node[agent] (aN) at (3.15,0)
        {Agent $N$\\$\mathcal{S}_N$};

        \node at (-2.10,0) {$\cdots$};
        \node at (0,0) {$\cdots$};
        \node at (2.10,0) {$\cdots$};

        \node[
        draw,
        rounded corners=3pt,
        minimum width=5.8cm,
        minimum height=1.0cm,
        align=center,
        fill=black!3
        ] (hub) at (0,-2.35)
        {
            Coordinator: common estimate $x_k$\\
            Cached vectors $a_{i,k}$, $z_{i,k}$ and constants $q_i$
        };

        \draw[dashed,gray]
        (a1.south) |- (hub.west);

        \draw[dashed,gray]
        (aN.south) |- (hub.east);

        \foreach \a/\idx in {ai/i,aj/j}{

            \draw[->,thick]
            ($(hub.north -| \a.south)+(-0.12,0)$)
            --
            node[midway,left,font=\scriptsize] {$x_k$}
            ($(\a.south)+(-0.12,0)$);

            \draw[->,thick]
            ($(\a.south)+(0.12,0)$)
            --
            node[midway,right,font=\scriptsize]
            {$T_{\idx}(x_k)$}
            ($(hub.north -| \a.south)+(0.12,0)$);
        }
        \node[anchor=north,font=\footnotesize]
        at ($(hub.south)+(0,-0.2)$)
        {$B=2,\quad \mathcal{A}_k=\{i,j\}$};
    \end{tikzpicture}
    \caption{Star communication architecture with selective
        information exchange. Solid arrows denote active
        communication links, whereas dashed lines denote inactive
        links. The illustrated case corresponds to $B=2$ with
        $\mathcal{A}_k=\{i,j\}$.}
    \label{fig:network}
\end{figure}
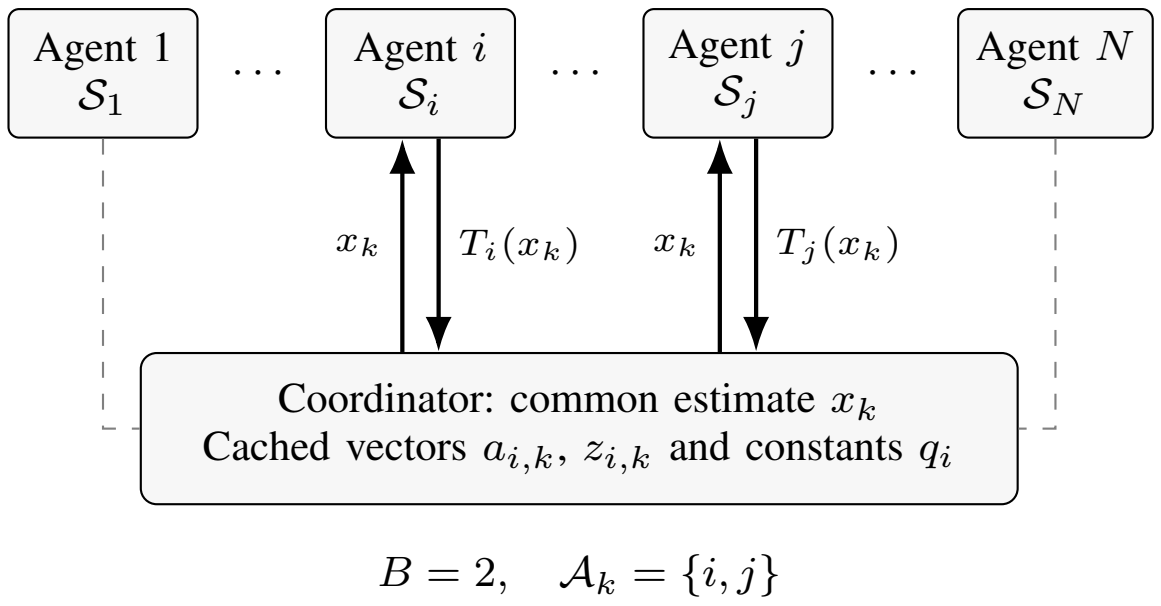

Consider a star-topology network consisting of $N$ sensing agents
and one central coordinating node, as illustrated in
Fig.~\ref{fig:network}.
Each sensing agent $i\in\mathcal{V}=\{1,\ldots,N\}$ possesses
a local dataset
$\mathcal{S}_i=\{S_{i,\ell}\}_{\ell=1}^{n_i}\subset \mathrm{SO}(3)$
containing $n_i\geq 1$ rotation measurements of an unknown
common attitude.
All measurements are expressed in a common reference frame
and remain fixed throughout the optimization process.
The coordinating node maintains a common rotation estimate
through information exchange with the sensing agents,
without direct inter-agent communication.
The objective is to minimize the aggregate intrinsic squared-distance cost
\begin{equation}
    \begin{aligned}
        F(R)&=\frac{1}{N}\sum_{i=1}^{N}\varphi_i(R),\\
        \varphi_i(R)&=\frac{1}{2n_i}\sum_{\ell=1}^{n_i}d^2(R,S_{i,\ell}),
    \end{aligned}
    \label{eq:rotation_cost}
\end{equation}
where $R\in \mathrm{SO}(3)$ denotes the rotation to be
estimated and $\varphi_i$ is the local objective associated
with sensing agent $i$.
The normalization in \eqref{eq:rotation_cost} assigns
equal total weight to each sensing agent.

To characterize the local geometry of the rotation averaging
problem, we impose the following assumption.

\begin{assumption}
    \label{ass:measurement}
    There exist a common reference rotation
    $C\in \mathrm{SO}(3)$, a feasible radius
    $0<r<\pi/2$, and agent-specific measurement bounds $0\leq\rho_i<\pi-r$ such that
    \begin{equation}
        d(C,S_{i,\ell})\leq\rho_i,\quad
        \forall i\in\mathcal{V},\ \ell=1,\ldots,n_i.
        \label{eq:measurement_concentration}
    \end{equation}
    The reference rotation $C$ and the feasible radius $r$
    are known to all nodes.
\end{assumption}

Under Assumption~\ref{ass:measurement}, define the closed
Euclidean ball $B_r$ and the corresponding feasible set
$\Omega_r\subset\mathrm{SO}(3)$ as
\begin{equation}
    B_r=\{x\in\mathbb{R}^3:\|x\|\leq r\},
    \label{eq:euclidean_ball}
\end{equation}
\begin{equation}
    \Omega_r=\{C\exp(\widehat{x}):x\in B_r\}.
    \label{eq:feasible_sets}
\end{equation}
The set $B_r$ is compact and convex, while $\Omega_r$
is compact and strongly geodesically convex since
$r<\pi/2$~\cite{hartley}.
The locally constrained intrinsic rotation averaging
problem is formulated as
\begin{equation}
    \min_{R\in\Omega_r}F(R).
    \label{eq:rotation_optimization}
\end{equation}

Note that the feasible radius $r$ can be smaller than
the measurement bounds $\rho_i$.
Thus, some measurements may lie outside $\Omega_r$,
while the rotation estimate is restricted to $\Omega_r$.

To reformulate \eqref{eq:rotation_optimization} in
Euclidean coordinates, introduce the mapping
\begin{equation}
    \Psi:B_r\to\Omega_r,\quad
    \Psi(x)=C\exp(\widehat{x}).
    \label{eq:coordinate_map}
\end{equation}
Since $r<\pi$, the mapping $\Psi$ is bijective.
Define the logarithmic residual associated with
measurement $S_{i,\ell}$ as
\begin{equation}
    e_{i,\ell}(x)=
    \left[\log\left(\Psi(x)^\top S_{i,\ell}\right)\right]^\vee.
    \label{eq:log_residual}
\end{equation}
Under Assumption~\ref{ass:measurement}, the triangle
inequality yields $d(\Psi(x),S_{i,\ell})\leq r+\rho_i<\pi$
for all $x\in B_r$.
Hence, $e_{i,\ell}$ is well defined and smooth on
an open neighborhood of $B_r$.

The local and aggregate objective functions in
exponential coordinates are defined as
\begin{equation}
    H(x)=\frac{1}{N}\sum_{i=1}^{N}h_i(x)=F(\Psi(x)),
    \label{eq:coordinate_objectives}
\end{equation}
\begin{equation}
    h_i(x)=\varphi_i(\Psi(x))
    =\frac{1}{2n_i}\sum_{\ell=1}^{n_i}
    \|e_{i,\ell}(x)\|^2.
    \label{eq:local_coordinate_objective}
\end{equation}
By the bijectivity of $\Psi$, minimizing $F$ over
$\Omega_r$ is equivalent to minimizing $H$ over $B_r$,
with the corresponding minimizers related by
$R^\star=\Psi(x^\star)$.

Conventional full-gradient methods require information exchange between the coordinating node and all sensing agents at each iteration.
However, in practical attitude estimation systems, such as networked camera systems, frequent information exchange may impose a substantial burden on shared communication channels.
To account for such practical limitations, we introduce the following assumption.

\begin{assumption}
    \label{ass:communication}
    The communication topology is fixed, and the
    coordinating node can perform reliable bidirectional
    information exchange with at most
    $B\in\{1,\ldots,N\}$ sensing agents per communication
    slot.
    All agent contacts incur equal communication costs,
    and the selected exchanges are completed before
    the common estimate is updated.
\end{assumption}

Let $\mathcal{A}_k\subseteq\mathcal{V}$ denote the set
of sensing agents selected for communication at
iteration $k$.
Under Assumptions~\ref{ass:measurement}
and~\ref{ass:communication}, we formulate the
communication-budgeted intrinsic rotation averaging
problem in exponential coordinates as
\begin{equation}
	\begin{aligned}
		\min_{x\in\mathbb{R}^3}\quad & H(x)\\
		\mathrm{s.t.}\quad & x\in B_r, |\mathcal{A}_k|\leq B,\quad \forall k\geq 0.
	\end{aligned}
	\label{eq:euclidean_optimization}
\end{equation}

The communication constraint governs agent participation
rather than the feasible set of the optimization problem.
The aim is to develop a semi-decentralized algorithm
that respects this budget, preserves iterate feasibility,
and provides R-linear convergence and computable error
bounds under suitable conditions.

\subsection{Communication-Budgeted Rotation Averaging (CBRA)}

To solve \eqref{eq:euclidean_optimization}, we develop a
semi-decentralized projected gradient algorithm with
geometry-dependent communication scheduling.
The sensing agents perform local gradient computations,
while the coordinating node selectively refreshes and
aggregates cached local information to update the common
rotation estimate.

Before the iterative process begins, each sensing
agent $i\in\mathcal{V}$ determines its measurement
bound $\rho_i$ satisfying Assumption~\ref{ass:measurement}, e.g.,
$\rho_i=\max_{\ell}d(C,S_{i,\ell})$, and computes
the geometry-dependent constant
\begin{equation}
    q_i=1-\chi(D_i)\beta^2(r)+\frac{rD_i}{6},
    \label{eq:q}
\end{equation}
where $D_i=r+\rho_i$,
$\beta(r)=\frac{2\sin(r/2)}{r}$, and
$\chi(D_i)=\frac{D_i}{2}\cot\left(\frac{D_i}{2}\right)$.

For each sensing agent, the coordinating node stores
the most recent query point $a_{i,k}\in B_r$ and
the corresponding local update vector $z_{i,k}$.
These variables are initialized as
\begin{equation}
    a_{i,0}=0,\quad
    z_{i,0}=\frac{1}{n_i}\sum_{\ell=1}^{n_i}
    e_{i,\ell}(0).
    \label{eq:init_cache}
\end{equation}
The coordinating node collects $q_i$ and $z_{i,0}$
from all sensing agents in $\lceil N/B\rceil$
communication slots, with at most $B$ agents
contacted per slot, and initializes the common
estimate as
\begin{equation}
    x_0=\Pi_{B_r}\left(
    \frac{1}{N}\sum_{i=1}^{N}z_{i,0}\right),
    \label{eq:init}
\end{equation}
where the Euclidean projection $\Pi_{B_r}$ onto
the closed ball $B_r$ is given by
\begin{equation}
    \Pi_{B_r}(z)=
    \begin{cases}
        z, & \|z\|\leq r,\\[2pt]
        \dfrac{r}{\|z\|}z, & \|z\|>r.
    \end{cases}
    \label{eq:proj}
\end{equation}

To establish convergence and error certification
of the proposed algorithm, we impose the following
average contraction condition.

\begin{assumption}
    \label{ass:q}
    The geometry-dependent constants $q_i$ given
    by \eqref{eq:q} satisfy
    \begin{equation}
        \bar q=\frac{1}{N}\sum_{i=1}^{N}q_i<1.
        \label{eq:avgq}
    \end{equation}
\end{assumption}

Assumption~\ref{ass:q} is directly verifiable at
initialization and does not require $q_i<1$ for every
agent.
Under this assumption, each iteration consists of the
following three steps.

\begin{algorithm}[!t]
    \caption{Communication-Budgeted Rotation Averaging (CBRA)}
    \label{alg:cbra}
    \begin{algorithmic}[1]
        \Require $C,r,B,\epsilon$; local datasets $\mathcal S_i$
        \Statex \textbf{Initialization:}
        \State Partition $\mathcal V$ into $\lceil N/B\rceil$
        batches of size at most $B$.
        \For{each initialization batch $\mathcal I$}
        \ForAll{$i\in\mathcal I$ in parallel}
        \State Agent $i$ determines $\rho_i$ and computes
        $q_i$ via \eqref{eq:q}.
        \State Compute $z_{i,0}$ via \eqref{eq:init_cache}.
        \State Send $q_i$ and $z_{i,0}$ to the coordinator.
        \State Set $a_i\gets0$, $z_i\gets z_{i,0}$
        at the coordinator.
        \EndFor
        \EndFor
        \State $x_0\gets\Pi_{B_r}\left(
        \frac{1}{N}\sum_{i=1}^{N}z_i\right)$, $k\gets0$
        \State $\bar q\gets\frac{1}{N}\sum_{i=1}^{N}q_i$
        \If{$\bar q\geq1$}
        \State \Return Certification condition not satisfied.
        \EndIf
        \Statex \textbf{Iteration:}
        \While{true}
        \State $s_{i,k}\gets q_i\|x_k-a_i\|$,
        $\forall i\in\mathcal V$
        \State $V_k\gets\frac{1}{N}\sum_{i=1}^{N}s_{i,k}$,
        $\mathcal C_k\gets\frac{V_k}{1-\bar q}$
        \If{$\mathcal C_k\leq\epsilon$}
        \State \Return $C\exp(\widehat{x_k})$,
        $\mathcal C_k$
        \EndIf
        \State $\mathcal A_k\gets
        \operatorname{Top}_B
        \{s_{i,k}:i\in\mathcal V\}$
        \State Coordinator sends $x_k$ to agents in
        $\mathcal A_k$.
        \ForAll{$i\in\mathcal A_k$ in parallel}
        \State $T_i(x_k)=x_k-\nabla h_i(x_k)$ .
        \State Send $T_i(x_k)$ to the coordinator.
        \State Set $a_i\gets x_k$, $z_i\gets T_i(x_k)$
        at the coordinator.
        \EndFor
        \State $x_{k+1}\gets\Pi_{B_r}\left(
        \frac{1}{N}\sum_{i=1}^{N}z_i\right)$
        \State $k\gets k+1$
        \EndWhile
    \end{algorithmic}
\end{algorithm}

\noindent\textbf{Step 1 (Communication Scheduling):}
To allocate the limited communication resources
according to the discrepancy between the current
and stored local information, the coordinating node
assigns a communication priority to each sensing
agent as
\begin{equation}
    s_{i,k}=q_i\|x_k-a_{i,k}\|,
    \quad i\in\mathcal{V}.
    \label{eq:score}
\end{equation}
The priority incorporates both the geometric
sensitivity of the local update map and the
displacement of the common estimate from its
most recent query point.
Accordingly, the coordinating node computes
\begin{equation}
    V_k=\frac{1}{N}\sum_{i=1}^{N}s_{i,k},
    \quad
    \mathcal{C}_k=\frac{V_k}{1-\bar q},
    \label{eq:certificate}
\end{equation}
where $\mathcal{C}_k$ serves as an error certificate
whose validity is established in Section~\ref{sec:theoretical_analysis}.
For a prescribed tolerance $\epsilon>0$, the
algorithm terminates with $R_k=\Psi(x_k)$ if
$\mathcal{C}_k\leq\epsilon$.

Otherwise, the coordinating node determines the
active agent set by solving
\begin{equation}
    \mathcal{A}_k\in
    \underset{\substack{
            \mathcal{A}\subseteq\mathcal{V}\\
            |\mathcal{A}|\leq B}}
    {\arg\max}
    \sum_{i\in\mathcal{A}}s_{i,k}.
    \label{eq:selection}
\end{equation}
The resulting scheduling rule is given by
\begin{equation}
    \mathcal{A}_k=
    \operatorname{Top}_B
    \{s_{i,k}:i\in\mathcal{V}\},
    \label{eq:top}
\end{equation}
where $\operatorname{Top}_B$ returns the indices
of the largest $B$ priorities, with ties resolved
in increasing index order.
Since the priorities are evaluated using only
the stored information, agent selection requires
no additional communication.
The coordinating node then transmits $x_k$ to
the selected sensing agents.

\noindent\textbf{Step 2 (Local Computation and Information Update):}
Upon receiving $x_k$, each selected sensing agent
$i\in\mathcal{A}_k$ independently computes the
Euclidean gradient of its local objective function.
Using the differential relation
$D\Psi(x)[v]=\Psi(x)\widehat{J_r(x)v}$
and the Riemannian metric on $\mathrm{SO}(3)$,
the chain rule yields
\begin{equation}
    \nabla h_i(x)=
    -\frac{J_r(x)^\top}{n_i}
    \sum_{\ell=1}^{n_i}e_{i,\ell}(x).
    \label{eq:gradient}
\end{equation}
Define the local update map as
$T_i(x)=x-\nabla h_i(x)$.
Each selected sensing agent evaluates $T_i(x_k)$
using its local rotation measurements and
transmits the resulting vector to the coordinating
node.

Upon receiving the updated vectors, the
coordinating node refreshes the stored information
according to
\begin{equation}
    (a_{i,k+1},z_{i,k+1})=
    \begin{cases}
        (x_k,T_i(x_k)), & i\in\mathcal{A}_k,\\
        (a_{i,k},z_{i,k}), & i\notin\mathcal{A}_k.
    \end{cases}
    \label{eq:refresh}
\end{equation}
Consequently, the relation
$z_{i,k}=T_i(a_{i,k})$ is maintained for every
sensing agent throughout the iterative process,
while only the information associated with the
selected agents is updated at each iteration.

\noindent\textbf{Step 3 (Aggregation and Projected Update):}
Based on the stored local update vectors, the
coordinating node updates the common
exponential-coordinate estimate according to
\begin{equation}
    x_{k+1}=\Pi_{B_r}\left(
    \frac{1}{N}\sum_{i=1}^{N}z_{i,k+1}\right).
    \label{eq:update}
\end{equation}
The updated estimate is then mapped back onto
$\mathrm{SO}(3)$ through $\Psi$, yielding
$R_{k+1}=\Psi(x_{k+1})=C\exp(\widehat{x}_{k+1})$.
The projection ensures that $x_{k+1}\in B_r$,
and hence $R_{k+1}\in\Omega_r$.

Unlike conventional full-gradient methods,
the proposed algorithm incorporates local
information from all sensing agents into each
update without requiring their simultaneous
participation.
In particular, when $B=N$, the proposed algorithm
reduces to the conventional projected gradient
iteration
$x_{k+1}=\Pi_{B_r}(x_k-\nabla H(x_k))$.

The complete CBRA procedure is summarized in
Algorithm~\ref{alg:cbra}.
In the next section, we derive explicit geometric bounds
on the local update maps and establish error certification,
R-linear convergence, and communication complexity guarantees.

\section{Theoretical Analysis}
\label{sec:theoretical_analysis}
\subsection{Geometric Bounds on Local Update Maps}

To establish the theoretical properties of the
proposed algorithm, we first derive explicit
Lipschitz bounds on the local update maps.
The analysis relies on three auxiliary geometric
estimates concerning the right Jacobian, covariant
acceleration, and Riemannian Hessian.

\begin{lemma}
    \label{lem:jacobian_bound}
    For any $x\in B_r$ and $v\in\mathbb R^3$,
    \begin{equation}
        \beta(r)\|v\|
        \leq\|J_r(x)v\|
        \leq\|v\|,
        \label{eq:jacobian_bound}
    \end{equation}
    where $\beta(r)=2\sin(r/2)/r$.
\end{lemma}

\begin{proof}
    Let $\theta=\|x\|$ and define
    $\eta(\theta)=2\sin(\theta/2)/\theta$,
    with $\eta(0)=1$.
    From the closed-form expression of $J_r(x)$
    in \eqref{eq:right_jacobian}~\cite{barfoot,sola}, the eigenvalues of
    $J_r(x)^\top J_r(x)$ are
    $1,\eta^2(\theta),\eta^2(\theta)$.
    Since $\eta(\theta)$ is decreasing on $[0,\pi)$
    and $\theta\leq r$, we have
    $\beta(r)\leq\eta(\theta)\leq1$.
    It follows that
    \begin{equation}
        \beta^2(r)I_3
        \preceq J_r(x)^\top J_r(x)
        \preceq I_3,
    \end{equation}
    Consequently, for any $v\in\mathbb R^3$,
    \begin{equation}
        \beta(r)^2\|v\|^2 \le\|J_r(x)v\|^2\le\|v\|^2.
    \end{equation}
    Taking square roots yields \eqref{eq:jacobian_bound}.
\end{proof}

We next establish a bound on the covariant
acceleration of curves induced by straight
lines in exponential coordinates.

\begin{lemma}
    \label{lem:acceleration_bound}
    For any $x\in B_r$ and $v\in\mathbb R^3$,
    consider the curve
    $\gamma(t)=C\exp(\widehat{x+tv})$.
    Then,
    \begin{equation}
        \begin{aligned}
            \|\nabla_{\dot\gamma}\dot\gamma(0)\|_{\gamma(0)}
            \leq\frac{\|x\|}{6}\|v\|^2 \leq\frac{r}{6}\|v\|^2,
        \end{aligned}
        \label{eq:acceleration_bound}
    \end{equation}
    where $\nabla_{\dot\gamma}\dot\gamma(0)$ is the covariant acceleration at $t=0$.
\end{lemma}

\begin{proof}
    Let $\omega(t)=J_r(x+tv)v$.
    By the differential of the exponential map,
    $\dot\gamma(t)=\gamma(t)\widehat{\omega(t)}$.
    Under the bi-invariant metric, the Levi-Civita
    connection yields
    \begin{equation}
        \begin{aligned}
            \nabla_{\dot\gamma}\dot\gamma(t)
            =\gamma(t)\left(
            \dot\omega(t)
            +\tfrac12\omega(t)\times\omega(t)
            \right)^\wedge=\gamma(t)\widehat{\dot\omega(t)},
        \end{aligned}
        \label{eq:covariant_acceleration}
    \end{equation}
    since $\omega(t)\times\omega(t)=0$.
    Consequently,
    \begin{equation}
        \|\nabla_{\dot\gamma}\dot\gamma(0)\|_{\gamma(0)}
        =\|DJ_r(x)[v]v\|.
        \label{eq:acceleration_norm}
    \end{equation}

    Differentiating the integral representation
    of $J_r(x)$ in \eqref{eq:right_jacobian}
    using the Fr\'echet derivative of the matrix
    exponential yields
    \begin{equation}
        DJ_r(x)[v]v
        =-\int_0^1\int_0^\tau
        \exp[-(\tau-s)\widehat{x}]
        \widehat{v}\exp(-s\widehat{x})v\,ds\,d\tau.
        \label{eq:jacobian_derivative}
    \end{equation}
    Since $\widehat{v}v=0$, this expression can be
    rewritten as
    \begin{equation}
        \begin{aligned}
            DJ_r(x)[v]v
            ={}&-\int_0^1\int_0^\tau
            \exp[-(\tau-s)\widehat{x}]\\
            &\quad\cdot\widehat{v}
            [\exp(-s\widehat{x})-I_3]v\,ds\,d\tau.
        \end{aligned}
        \label{eq:refined_jacobian_derivative}
    \end{equation}
    By the orthogonality of the matrix exponentials,
    \begin{equation}
        \|\exp(-s\widehat{x})-I_3\|_2
        \leq\int_0^s
        \|\exp(-u\widehat{x})\widehat{x}\|_2\,du
        =s\|x\|,
    \end{equation}
    where $\|\cdot\|_2$ denotes the matrix spectral
    norm. Using $\|\widehat{v}\|_2=\|v\|$ in
    \eqref{eq:refined_jacobian_derivative} gives
    \begin{equation}
        \|DJ_r(x)[v]v\|
        \leq\int_0^1\int_0^\tau
        s\|x\|\|v\|^2\,ds\,d\tau
        =\frac{\|x\|}{6}\|v\|^2.
    \end{equation}
    Combining this estimate with
    \eqref{eq:acceleration_norm} and using
    $\|x\|\leq r$ proves
    \eqref{eq:acceleration_bound}.
\end{proof}

We now establish geometry-dependent bounds
on the Riemannian gradient and Hessian of
each local objective function.

\begin{lemma}
    \label{lem:riemannian_hessian}
    Under Assumption~\ref{ass:measurement},
    for any $R\in\Omega_r$, $i\in\mathcal V$,
    and $U\in T_R\mathrm{SO}(3)$,
    \begin{equation}
        \|\operatorname{grad}\varphi_i(R)\|_R
        \leq D_i,
        \label{eq:riemannian_gradient_bound}
    \end{equation}
    and
    \begin{equation}
        \begin{aligned}
            \chi(D_i)\|U\|_R^2
            \leq\operatorname{Hess}
            \varphi_i(R)[U,U]\leq\|U\|_R^2,
        \end{aligned}
        \label{eq:riemannian_hessian_bound}
    \end{equation}
    where $D_i=r+\rho_i$, $\chi(\delta)=\frac{\delta}{2}
    \cot\left(\frac{\delta}{2}\right)$ with
    $\chi(0)=1$, and $\operatorname{Hess}\varphi_i(R)[U,U]$
    denotes the Riemannian Hessian quadratic form
    of $\varphi_i$ at $R$ along $U$.
\end{lemma}

\begin{proof}
    Let $\delta_{i,\ell}=d(R,S_{i,\ell})$.
    By Assumption~\ref{ass:measurement} and
    the triangle inequality,
    \begin{equation}
        \begin{aligned}
            \delta_{i,\ell}
            \leq d(R,C)+d(C,S_{i,\ell})\leq D_i<\pi.
        \end{aligned}
    \end{equation}

    For the squared-distance function
    $\varphi_{i,\ell}(R)=\frac12d^2(R,S_{i,\ell})$,
    the Riemannian gradient satisfies
    \begin{equation}
        \|\operatorname{grad}
        \varphi_{i,\ell}(R)\|_R
        =\delta_{i,\ell}\leq D_i.
    \end{equation}
    Since
    $\varphi_i(R)=\frac{1}{n_i}
    \sum_{\ell=1}^{n_i}\varphi_{i,\ell}(R)$,
    the triangle inequality gives
    \begin{equation}
        \begin{aligned}
            \|\operatorname{grad}\varphi_i(R)\|_R
            \leq\frac{1}{n_i}
            \sum_{\ell=1}^{n_i}
            \|\operatorname{grad}
            \varphi_{i,\ell}(R)\|_R\leq D_i,
        \end{aligned}
    \end{equation}
    which proves \eqref{eq:riemannian_gradient_bound}.

    From~\cite[Table~3]{hartley}, the eigenvalues of the Riemannian Hessian
    of $\varphi_{i,\ell}$ are given by
    \begin{equation}
        \lambda_1=1,\qquad
        \lambda_2=\lambda_3=\chi(\delta_{i,\ell}).
    \end{equation}
    Since $\chi$ is decreasing on $[0,\pi)$,
    we have
    $\chi(D_i)\leq\chi(\delta_{i,\ell})\leq1$.
    By the spectral bounds of the self-adjoint
    Riemannian Hessian,
    \begin{equation}
        \begin{aligned}
            \chi(D_i)\|U\|_R^2
            \leq\operatorname{Hess}
            \varphi_{i,\ell}(R)[U,U]\leq\|U\|_R^2.
        \end{aligned}
    \end{equation}
    Averaging over all local measurements of
    agent $i$ yields
    \eqref{eq:riemannian_hessian_bound}.
\end{proof}

Combining the preceding geometric estimates,
we establish explicit Euclidean Hessian bounds
and characterize the Lipschitz properties of
the local update maps.

\begin{theorem}
    \label{thm:euclidean_hessian}
    Under Assumption~\ref{ass:measurement},
    for any $x\in B_r$ and $i\in\mathcal V$,
    \begin{equation}
        m_iI_3
        \preceq\nabla^2h_i(x)
        \preceq L_iI_3,
        \label{eq:local_hessian_general}
    \end{equation}
    where
    \begin{equation}
        \begin{aligned}
            m_i&=\chi(D_i)\beta^2(r)-\frac{rD_i}{6},\\
            L_i&=1+\frac{rD_i}{6}.
        \end{aligned}
        \label{eq:hessian_constants}
    \end{equation}
    Consequently, the local update map
    $T_i(x)=x-\nabla h_i(x)$ satisfies
    \begin{equation}
        \|T_i(x)-T_i(y)\|
        \leq q_i\|x-y\|,
        \quad x,y\in B_r,
        \label{eq:local_lipschitz}
    \end{equation}
    where $q_i$ is given by \eqref{eq:q}.
\end{theorem}

\begin{proof}
        Under Assumption~\ref{ass:measurement},
        $d(\Psi(x),S_{i,\ell})\leq D_i<\pi$ for all
        $x\in B_r$ and $\ell=1,\ldots,n_i$.
        Hence, each $h_i$ is twice continuously
        differentiable on an open neighborhood of $B_r$.

        Fix $x\in B_r$ and $v\in\mathbb R^3$, and let
        $\gamma(t)=\Psi(x+tv)$.
        Set $R=\gamma(0)$, $U=\dot\gamma(0)$, and
        $a=\nabla_{\dot\gamma}\dot\gamma(0)$.
        Since $h_i(x+tv)=\varphi_i(\gamma(t))$,
        the second-order chain rule yields
        \begin{equation}
            \begin{aligned}
                v^\top\nabla^2h_i(x)v
                &=\underbrace{\operatorname{Hess}\varphi_i(R)[U,U]}_{\mathcal I_1}\\
                &\quad+\underbrace{\langle\operatorname{grad}\varphi_i(R),
                a\rangle_R}_{\mathcal I_2}.
            \end{aligned}
            \label{eq:second_order_chain}
        \end{equation}

        We first bound $\mathcal I_1$.
        By the differential of $\Psi$,
        $U=R\widehat{J_r(x)v}$, and hence
        $\|U\|_R=\|J_r(x)v\|$.
        Applying Lemmas~\ref{lem:jacobian_bound}
        and~\ref{lem:riemannian_hessian} gives
        \begin{equation}
            \chi(D_i)\beta^2(r)\|v\|^2
            \leq\mathcal I_1\leq\|v\|^2.
            \label{eq:pullback_first_term}
        \end{equation}

        Next, we bound $\mathcal I_2$.
        By Lemmas~\ref{lem:acceleration_bound}
        and~\ref{lem:riemannian_hessian},
        we have $\|a\|_R\leq\frac{r}{6}\|v\|^2$
        and $\|\operatorname{grad}\varphi_i(R)\|_R
        \leq D_i$.
        The Cauchy--Schwarz inequality then yields
        \begin{equation}
            |\mathcal I_2|\leq
            \|\operatorname{grad}\varphi_i(R)\|_R
            \|a\|_R
            \leq\frac{rD_i}{6}\|v\|^2.
        \end{equation}
        Consequently,
        \begin{equation}
            -\frac{rD_i}{6}\|v\|^2
            \leq\mathcal I_2\leq\frac{rD_i}{6}\|v\|^2.
            \label{eq:pullback_second_term}
        \end{equation}

        Combining \eqref{eq:second_order_chain},
        \eqref{eq:pullback_first_term}, and
        \eqref{eq:pullback_second_term} yields
        \begin{equation}
            m_i\|v\|^2
            \leq v^\top\nabla^2h_i(x)v
            \leq L_i\|v\|^2.
        \end{equation}
        Since $v$ is arbitrary and $\nabla^2h_i(x)$
        is symmetric, \eqref{eq:local_hessian_general}
        follows.

        We now establish the Lipschitz bound on $T_i$.
        Since $DT_i(x)=I_3-\nabla^2h_i(x)$,
        the Hessian bounds in
        \eqref{eq:local_hessian_general} imply
        \begin{equation}
            \|DT_i(x)\|_2
            \leq\max\{1-m_i,L_i-1\}.
        \end{equation}
        Noting that $0<\chi(D_i)\beta^2(r)\leq1$,
        we have $1-m_i\geq L_i-1$, and hence
        \begin{equation}
            \begin{aligned}
                \|DT_i(x)\|_2
                &\leq 1-m_i\\
                &=1-\chi(D_i)\beta^2(r)
                +\frac{rD_i}{6}=q_i.
            \end{aligned}
            \label{eq:update_jacobian_bound}
        \end{equation}
        By the convexity of $B_r$, for any $x,y\in B_r$,
        the fundamental theorem of calculus gives
        \begin{equation}
            T_i(x)-T_i(y)
            =\int_0^1 DT_i(y+t(x-y))(x-y)\,dt.
        \end{equation}
        Taking norms and applying
        \eqref{eq:update_jacobian_bound} yields
        \begin{equation}
            \|T_i(x)-T_i(y)\|
            \leq q_i\|x-y\|,
        \end{equation}
        which proves \eqref{eq:local_lipschitz}.
\end{proof}

\begin{remark} Let $\Delta=\max\{r,\rho_1,\ldots,\rho_N\}$. The expansions $\beta^2(r)=1-r^2/12+O(r^4)$ and $\chi(D_i)=1-D_i^2/12+O(D_i^4)$ imply \begin{equation} q_i=\frac{(2r+\rho_i)^2}{12}+O(\Delta^4) \label{eq:asymp} \end{equation} as $\Delta\to0$. This quadratic dependence explains why cached update vectors can be considerably less sensitive to state changes than cached gradients. The bound \eqref{eq:q} is a sufficient uniform estimate, not the exact Lipschitz constant. \end{remark}

\subsection{Convergence and Communication Complexity}
\label{subsec:convergence}

With the geometric bounds on the local update maps
established above, we now analyze the theoretical
properties of the proposed algorithm. We first
establish iterate feasibility and derive a computable
error certificate. We then characterize the
R-linear convergence rate as a function of the
communication budget and quantify the communication
complexity required to attain a prescribed accuracy.

\begin{theorem}
    \label{thm:certificate}
    Under Assumptions~\ref{ass:measurement}--
    \ref{ass:q}, problem
    \eqref{eq:euclidean_optimization} admits a
    unique minimizer $x^\star$, and problem
    \eqref{eq:rotation_optimization} admits the
    unique minimizer $R^\star=\Psi(x^\star)$.
    Moreover, the estimates generated by
    Algorithm~\ref{alg:cbra} satisfy
    $x_k\in B_r$, $R_k\in\Omega_r$, and
    \begin{equation}
        d(R_k,R^\star)
        \leq\|x_k-x^\star\|
        \leq\frac{V_k}{1-\bar q}
        =\mathcal{C}_k
        \label{eq:certthm}
    \end{equation}
    for all generated iterates.
\end{theorem}

\begin{proof}
    By Theorem~\ref{thm:euclidean_hessian}
    and the definition of $q_i$ in \eqref{eq:q},
    we have $m_i=1-q_i$ and $L_i\leq1+q_i$.
    Since $H(x)=\frac{1}{N}\sum_{i=1}^{N}h_i(x)$,
    it follows that
    \begin{equation}
        (1-\bar q)I_3
        \preceq\nabla^2H(x)
        \preceq(1+\bar q)I_3,
        \quad x\in B_r.
        \label{eq:Hbound}
    \end{equation}
    Under Assumption~\ref{ass:q}, $H$ is
    $(1-\bar q)$-strongly convex on $B_r$.
    Since $B_r$ is compact and convex, continuity
    and strong convexity of $H$ ensure the existence
    and uniqueness of $x^\star$.
    The bijection $\Psi$ between $B_r$ and $\Omega_r$
    further ensures the uniqueness of
    $R^\star=\Psi(x^\star)$.

    By the first-order optimality condition for
    constrained convex optimization,
    $x^\star=\Pi_{B_r}(x^\star-\nabla H(x^\star))$.
    Using the definition of $T_i$, we obtain
    \begin{equation}
        x^\star=\Pi_{B_r}\left(
        \frac{1}{N}\sum_{i=1}^{N}T_i(x^\star)
        \right).
        \label{eq:star}
    \end{equation}

    We next establish iterate feasibility and
    the cache consistency relation.
    The projection in \eqref{eq:init} and
    \eqref{eq:update} ensures that $x_k\in B_r$,
    and hence $R_k\in\Omega_r$.
    Since $a_{i,0}=0$ and $z_{i,0}=T_i(0)$,
    the refresh rule \eqref{eq:refresh} preserves
    $a_{i,k}\in B_r$ and
    $z_{i,k}=T_i(a_{i,k})$.
    Consequently, the following invariant holds:
    \begin{equation}
        x_k=\Pi_{B_r}\left(
        \frac{1}{N}\sum_{i=1}^{N}T_i(a_{i,k})
        \right).
        \label{eq:invariant}
    \end{equation}

    Comparing \eqref{eq:invariant} with
    \eqref{eq:star}, and using the nonexpansiveness
    of the Euclidean projection together with
    \eqref{eq:local_lipschitz}, yields
    \begin{equation}
        \begin{aligned}
            \|x_k-x^\star\|
            &\leq\frac{1}{N}\sum_{i=1}^{N}
            \|T_i(a_{i,k})-T_i(x^\star)\|\\
            &\leq\frac{1}{N}\sum_{i=1}^{N}
            q_i\|a_{i,k}-x^\star\|\\
            &\leq\frac{1}{N}\sum_{i=1}^{N}
            q_i\|a_{i,k}-x_k\|
            +\bar q\|x_k-x^\star\|\\
            &=V_k+\bar q\|x_k-x^\star\|.
        \end{aligned}
        \label{eq:certproof}
    \end{equation}
    Since $\bar q<1$, rearranging
    \eqref{eq:certproof} gives
    \begin{equation}
        \|x_k-x^\star\|
        \leq\frac{V_k}{1-\bar q}
        =\mathcal{C}_k.
    \end{equation}

    To establish the rotation error bound,
    consider the curve
    $\zeta(t)=\Psi((1-t)x^\star+tx_k)$,
    $t\in[0,1]$.
    By the convexity of $B_r$, its coordinate
    representation remains in $B_r$.
    The differential of $\Psi$ and
    Lemma~\ref{lem:jacobian_bound} imply that
    $\|\dot\zeta(t)\|_{\zeta(t)}
    \leq\|x_k-x^\star\|$.
    Since the Riemannian distance does not exceed
    the length of any joining curve,
    \begin{equation}
        d(R_k,R^\star)
        \leq\int_0^1
        \|\dot\zeta(t)\|_{\zeta(t)}\,dt
        \leq\|x_k-x^\star\|.
    \end{equation}
    Combining the preceding inequalities
    proves \eqref{eq:certthm}.
\end{proof}

\begin{remark}
    The certificate \eqref{eq:certthm} is computable
    without knowing $x^\star$ and remains valid
    even when the minimizer lies on the boundary
    of $B_r$, where $\nabla H(x^\star)$ need not vanish.
    It bounds the optimization error relative to
    the constrained rotation averaging solution
    $R^\star$, rather than the estimation error
    relative to the unknown true attitude.
\end{remark}

Having established a computable upper bound on
the rotation optimization error, we next examine
how selective cache refreshes affect its decay.
The following result establishes an R-linear convergence
rate that explicitly depends on the communication
budget and the aggregate geometric sensitivity.

\begin{theorem}
    \label{thm:rate}
Under Assumptions~\ref{ass:measurement}--
\ref{ass:q}, for any communication budget
$B\in\{1,\ldots,N\}$, each executed iteration of
Algorithm~\ref{alg:cbra} satisfies
\begin{equation}
    V_{k+1}\leq\lambda_B V_k,
    \qquad
    \lambda_B=1-\frac{B}{N}(1-\bar q).
    \label{eq:rate}
\end{equation}
Moreover, every generated estimate satisfies
\begin{equation}
    d(R_k,R^\star)\leq\|x_k-x^\star\|
    \leq\mathcal{C}_k
    \leq\lambda_B^k\mathcal{C}_0.
    \label{eq:linear}
\end{equation}
If the stopping criterion is disabled, $x_k$ and
$R_k$ converge R-linearly to $x^\star$ and $R^\star$,
respectively, with a guaranteed factor $\lambda_B$.
\end{theorem}

\begin{proof}
    We first bound the displacement of the
    common estimate induced by a selective
    cache refresh.
    By \eqref{eq:invariant}, the refresh rule
    \eqref{eq:refresh}, and the nonexpansiveness
    of the Euclidean projection,
    \begin{equation}
        \begin{aligned}
            \|x_{k+1}-x_k\|
            &\leq\frac{1}{N}
            \sum_{i\in\mathcal{A}_k}
            \|T_i(x_k)-T_i(a_{i,k})\|\\
            &\leq\frac{1}{N}
            \sum_{i\in\mathcal{A}_k}s_{i,k},
        \end{aligned}
        \label{eq:move}
    \end{equation}
    where the last inequality follows from
    \eqref{eq:local_lipschitz} and
    \eqref{eq:score}.

    We next establish a recursive bound on
    the aggregate cache error bound $V_k$.
    By the triangle inequality,
    \begin{equation}
        \begin{aligned}
            V_{k+1}
            &=\frac{1}{N}\sum_{i=1}^{N}
            q_i\|x_{k+1}-a_{i,k+1}\|\\
            &\leq\frac{1}{N}\sum_{i=1}^{N}
            q_i\|x_k-a_{i,k+1}\|
            +\bar q\|x_{k+1}-x_k\|\\
            &=V_k-\frac{1}{N}
            \sum_{i\in\mathcal{A}_k}s_{i,k}
            +\bar q\|x_{k+1}-x_k\|.
        \end{aligned}
        \label{eq:Vstep}
    \end{equation}
    The last equality follows from
    \eqref{eq:refresh}, since $a_{i,k+1}=x_k$
    for $i\in\mathcal{A}_k$, whereas
    $a_{i,k+1}=a_{i,k}$ for
    $i\notin\mathcal{A}_k$.

    Combining \eqref{eq:move} and
    \eqref{eq:Vstep} yields
    \begin{equation}
        V_{k+1}
        \leq V_k-\frac{1-\bar q}{N}
        \sum_{i\in\mathcal{A}_k}s_{i,k}.
        \label{eq:descent}
    \end{equation}
    This inequality holds for any admissible
    active agent set.

    Under the Top-$B$ scheduling rule
    \eqref{eq:top}, the average of the selected
    priorities is no smaller than the average
    of all priorities. Hence,
    \begin{equation}
        \sum_{i\in\mathcal{A}_k}s_{i,k}
        \geq\frac{B}{N}\sum_{i=1}^{N}s_{i,k}
        =BV_k.
        \label{eq:topproof}
    \end{equation}
    Substituting \eqref{eq:topproof} into
    \eqref{eq:descent} gives
    \begin{equation}
        V_{k+1}
        \leq\left(1-\frac{B}{N}(1-\bar q)\right)V_k,
    \end{equation}
    which proves \eqref{eq:rate}.

    Since $r>0$ and $0<\bar q<1$, we have
    $0<\lambda_B<1$ for every
    $B\in\{1,\ldots,N\}$.
    Recursively applying \eqref{eq:rate} gives
    $V_k\leq\lambda_B^kV_0$.
    By the definition of $\mathcal{C}_k$,
    \begin{equation}
        \mathcal{C}_k
        \leq\lambda_B^k\mathcal{C}_0.
    \end{equation}
    The error bound \eqref{eq:linear} follows from
    Theorem~\ref{thm:certificate} and implies R-linear
    convergence when the iterations are continued
    without the stopping criterion.
\end{proof}

\begin{remark}
    The Top-$B$ rule maximizes the lower bound on
    the single-slot certificate reduction implied by
    \eqref{eq:descent} and ensures R-linear convergence
    even for $B=1$, without requiring a bounded-cache-age
    assumption. 
    This does not imply that the cumulative communication cost is optimal.
    The certificate is monotonically nonincreasing,
    whereas the actual rotation error and objective
    value need not be.
\end{remark}

The explicit convergence factor in \eqref{eq:rate}
further enables a quantitative characterization
of the communication resources required to attain
a prescribed optimization accuracy.

\begin{corollary}
    \label{cor:complexity}
    Under the assumptions of
    Theorem~\ref{thm:rate}, let $\epsilon>0$
    be a prescribed rotation optimization tolerance
    and define
    \begin{equation}
        K_\epsilon=
        \begin{cases}
            0,
            &\mathcal{C}_0\leq\epsilon,\\[3pt]
            \displaystyle
            \left\lceil
            \frac{\ln(\mathcal{C}_0/\epsilon)}
            {-\ln\lambda_B}
            \right\rceil,
            &\mathcal{C}_0>\epsilon.
        \end{cases}
        \label{eq:K}
    \end{equation}
    Then Algorithm~\ref{alg:cbra} terminates
    with a certified rotation error no greater
    than $\epsilon$ within at most
    \begin{equation}
        K_{\mathrm{total}}
        \leq\left\lceil\frac{N}{B}\right\rceil
        +K_\epsilon
        \label{eq:totalK}
    \end{equation}
    communication slots.
    Moreover, both the cumulative number of
    agent contacts and the number of local
    update evaluations are bounded by
    \begin{equation}
        M_{\mathrm{total}}
        \leq N+BK_\epsilon.
        \label{eq:totalM}
    \end{equation}
\end{corollary}

\begin{proof}
    By \eqref{eq:linear},
    $\mathcal{C}_k\leq\lambda_B^k\mathcal{C}_0$.
    If $\mathcal{C}_0\leq\epsilon$, the stopping
    criterion is satisfied at initialization.
    Otherwise, the condition
    $\lambda_B^k\mathcal{C}_0\leq\epsilon$
    is guaranteed whenever $k\geq K_\epsilon$,
    with $K_\epsilon$ given by \eqref{eq:K}.
    Thus, the algorithm requires at most
    $K_\epsilon$ iteration updates to attain
    the prescribed accuracy.

    The initialization involves $N$ agent contacts
    and local update evaluations, performed over
    $\lceil N/B\rceil$ communication slots.
    Each subsequent iteration update requires
    one communication slot and at most $B$
    agent contacts and local update evaluations.
    Summing these costs yields
    \eqref{eq:totalK} and \eqref{eq:totalM}.
\end{proof}

Since $a_{i,0}=0$ and $x_0\in B_r$, the initial
certificate satisfies
$\mathcal{C}_0\leq r\bar q/(1-\bar q)$,
providing an a priori bound for communication
complexity analysis. Under the adopted
communication model, the total scalar payload
is at most $4N+6BK_\epsilon$, excluding protocol
overhead and final estimate dissemination.

\section{Numerical Experiments}

\subsection{Experimental Setup}
Numerical experiments are conducted to evaluate the
communication efficiency of CBRA and illustrate
the theoretical results under different communication
budgets and measurement geometries.

Set $C=I_3$, $N=50$, and $n_i=20$ for all
$i\in\mathcal V$.
Let $R_{\max}$ denote the maximum radius used to
generate rotation measurements.
To introduce geometric heterogeneity, a randomly
selected $80\%$ of the agents are assigned generating
radii $\widetilde{\rho}_i=0.15R_{\max}$, while the
remaining agents are assigned
$\widetilde{\rho}_i=R_{\max}$.
The rotation measurements are generated as
\begin{equation}
    \begin{aligned}
        u_{i,\ell}
        &=\frac{\xi_{i,\ell}+b}{\|\xi_{i,\ell}+b\|},\\
        v_{i,\ell}
        &=\widetilde{\rho}_i t_{i,\ell}u_{i,\ell},\\
        S_{i,\ell}
        &=\exp(\widehat{v}_{i,\ell}),
    \end{aligned}
    \label{eq:data}
\end{equation}
where $\xi_{i,\ell}\sim\mathcal N(0,I_3)$ and
$t_{i,\ell}\sim\mathcal U[0.5,1]$ are sampled
independently, and $b=(0.6,-0.15,0.3)^\top$.
Each agent computes its measurement bound as
$\rho_i=\max_\ell\|v_{i,\ell}\|$.

Four baselines are considered: (i) \emph{batched projected
gradient (PG)}~\cite{bertsekas}, which aggregates all local
updates at a fixed query point over $\lceil N/B\rceil$ slots;
(ii) \emph{Cyclic}, a projected batched adaptation of
DIAG~\cite{diag} with a fixed cyclic order; (iii) \emph{Random}, which selects $B$
distinct agents uniformly at random at each slot; and
(iv) \emph{Distance}, which selects the $B$ largest
$\|x_k-a_{i,k}\|$. Cyclic, Random, and Distance differ
from CBRA only in the scheduling rule. In particular,
Distance isolates the effect of the geometry-dependent
weights.

Each configuration is evaluated over 30 independent measurement realizations, with all methods using the same measurement data and initialization, a unit step size, and the same certificate-based stopping criterion ($\epsilon=10^{-6}$ rad) at their respective aggregation events.
Random uses reproducible scheduling seeds independent of data generation; priority ties are
resolved by agent index.
All costs include initialization.
For evaluation only, a high-accuracy reference solution
is computed offline by full projected gradient iterations
until $\|x-T(x)\|/(1-\bar q)\leq10^{-13}$, where
$T(x)=\Pi_{B_r}(N^{-1}\sum_iT_i(x))$.

\subsection{Convergence and Communication Performance}
\begin{figure}[!t]
    \centering
    \includegraphics[width=0.95\columnwidth]{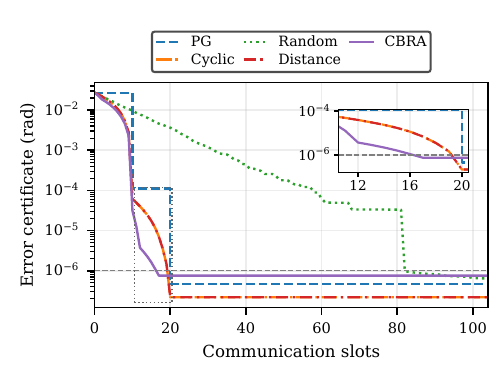}
    \caption{Mean error certificate ($B=5$, $r=R_{\max}=0.8$).
        Slot zero follows initialization; terminal values are
        retained only for averaging all 30 trials. The dashed
        horizontal line denotes $\epsilon=10^{-6}$ rad.
        The inset magnifies the local region near the prescribed tolerance.
        Cyclic and Distance nearly overlap.}
    \label{fig:cert}
\end{figure}

We first consider $B=5$ and $r=R_{\max}=0.8$.
The mean value of $\bar q$ across trials is $0.2872$,
with $\bar q<1$ in every trial.
Fig.~\ref{fig:cert} shows the evolution of the mean
error certificate.
PG exhibits a staircase profile because each update
requires information from all agents, whereas the
incremental methods update the estimate at each
executed communication slot.
All methods achieve the prescribed certified accuracy,
with CBRA requiring the fewest communication slots
on average.

\begin{table}[!t]
    \centering
    \caption{Mean agent contacts (communication slots)
        for different budgets ($r=R_{\max}=0.8$).}
    \label{tab:budget}
    \footnotesize
    \setlength{\tabcolsep}{2pt}
    \begin{tabular*}{\columnwidth}{@{\extracolsep{\fill}}lrrr@{}}
        \toprule
        Method & $B=5$ & $B=10$ & $B=20$\\
        \midrule
        PG & 150.00 (30.00) & 150.00 (15.00) & 150.00 (9.00)\\
        Cyclic & 147.33 (29.47) & 148.67 (14.87) & 167.33 (8.87)\\
        Random & 363.17 (72.63) & 329.67 (32.97) & 314.67 (16.23)\\
        Distance & 147.33 (29.47) & 148.67 (14.87) & 167.33 (8.87)\\
        CBRA & \textbf{134.33 (26.87)} & \textbf{140.00 (14.00)} & \textbf{150.00 (8.00)}\\
        \bottomrule
    \end{tabular*}
\end{table}

As reported in Table~\ref{tab:budget}, for $B=5$,
CBRA reduces the mean number of agent contacts by
$10.44\%$, $8.82\%$, and $63.01\%$ relative to PG,
Cyclic, and Random, respectively.
Cyclic and Distance yield identical contact counts,
whereas CBRA requires fewer contacts than Distance
in 29 of the 30 trials and the same number in the
remaining trial.
Notably, CBRA, Cyclic, and Distance first reach the
reference-error tolerance after an average of
100 contacts.
This indicates that the benefit of geometry-dependent
weighting in this setting lies primarily in reducing
the additional communication required to certify
the prescribed accuracy.

Increasing $B$ from 5 to 20 reduces the mean number
of communication slots required by CBRA from
26.87 to 8.00, while increasing the mean contact
count from 134.33 to 150.00.
For $B=20$, CBRA requires fewer communication slots
on average than all four baselines and matches PG
in terms of the mean contact count.
These results illustrate the trade-off between
communication rounds and cumulative agent contacts.

\subsection{Effects of Measurement Geometry}
We next fix $B=5$ and retain the heterogeneous
radius assignment while varying the measurement
geometry. In addition to the main setting, we
consider a more concentrated setting with
$r=R_{\max}=0.4$ and a more dispersed setting with
$r=0.8$ and $R_{\max}=2.0$.

\begin{table}[!t]
    \centering
    \caption{Mean geometric constants and agent contacts
        for different measurement geometries ($B=5$).
        All entries are averaged over 30 trials.}
    \label{tab:geometry}
    \footnotesize
    \setlength{\tabcolsep}{1pt}
    \begin{tabular*}{\columnwidth}{@{\extracolsep{\fill}}lrrrrrr@{}}
        \toprule
        Setting & $\bar q$ & PG & Cyclic & Random & Distance & CBRA\\
        \midrule
        Concentrated & 0.0725 & 150.00 & 112.00 & 269.50 & 112.00 & \textbf{100.00}\\
        Main & 0.2872 & 150.00 & 147.33 & 363.17 & 147.33 & \textbf{134.33}\\
        Dispersed & 0.4570 & 250.00 & 191.00 & 467.50 & 191.00 & \textbf{160.33}\\
        \bottomrule
    \end{tabular*}
\end{table}

Table~\ref{tab:geometry} shows that CBRA requires
fewer agent contacts on average than all four baselines
in the three heterogeneous settings. In the concentrated
setting, the smaller geometric constants yield tighter
Lipschitz bounds on the local update maps, consistent
with the established quadratic scaling.

In the dispersed setting, $q_i>1$ for 9--10 agents
in each trial, whereas $\bar q<1$ holds in all trials.
CBRA achieves the prescribed certified accuracy with
$35.87\%$ and $16.06\%$ fewer agent contacts on
average than PG and Distance, respectively.
This illustrates the applicability of the average
contraction condition when individual geometric bounds
do not certify local contractivity.

\section{Conclusion}
This paper investigated the rotation averaging problem
on $\mathrm{SO}(3)$ under communication budget constraints.
A communication-budgeted rotation averaging (CBRA)
algorithm was developed within a semi-decentralized
projected gradient framework, employing geometry-dependent
communication scheduling to selectively refresh cached
local update vectors.
By establishing explicit Lipschitz bounds on the local
update maps, we derived a computable error certificate,
a budget-dependent R-linear convergence rate, and explicit
communication complexity bounds under an average
contraction condition, without requiring individual
local update maps to be contractive.
Numerical experiments illustrated the theoretical
results and demonstrated the communication efficiency
of CBRA in achieving certified accuracy under
heterogeneous measurement geometries.

\end{document}